\documentclass{amsart}
\usepackage{amssymb, url}
\numberwithin{equation}{section}
\theoremstyle{definition}
\newtheorem{thm}{Theorem}[section]
\newtheorem{prop}[thm]{Proposition}

\newtheorem{lem}[thm]{Lemma}
\newtheorem{rem}[thm]{Remark}
\newtheorem{cor}[thm]{Corollary}
\newtheorem{ex}[thm]{Example}
\newtheorem*{ack}{Acknowledgments}
\newtheorem*{mt}{Main Theorem}
\newtheorem*{AID}{AI Disclosure}
\def\Bir{\mathop{\mathrm{Bir}}\nolimits}
\def\GL{\mathop{\mathrm{GL}}\nolimits}
\def\PGL{\mathop{\mathrm{PGL}}\nolimits}
\title[A criterion for quasi-Galois points]{A criterion for quasi-Galois points}
\author[S.~Taki]{Shingo Taki}
\address{Department of Mathematics, Tokai University,
4-1-1, Kitakaname, Hiratsuka, Kanagawa, 259-1292, Japan}
\email{staki@tokai.ac.jp}
\urladdr{https://taki.sm.u-tokai.ac.jp}
\date{\today}
\dedicatory{}
\thanks{}
\begin{document}

\begin{abstract}
This paper is devoted to a study of quasi-Galois points for smooth hypersurfaces of degree 4 or higher in a projective space.
We show that the associated birational automorphism group is 
cyclic and compute its order from divisibility relations among the polar hypersurfaces.
This gives a criterion to determine whether a given point is quasi-Galois.
We also explain why the criterion fails for cubic surfaces, 
demonstrating that the divisibility condition characterizes Eckardt points.
\end{abstract}

\maketitle

\section{Introduction}\label{Introduction}
In algebraic geometry, hypersurfaces in a projective space are among the most classical and most fundamental objects of study.  
Since a single equation defines a hypersurface, the study appears simple.
However, the geometry hidden in that equation is rich, and questions it raises are far from easy.  
One way to study this geometry is to see a hypersurface $V$ from a point $P$,
i.e., a projection from $P$ presents $V$ as a finite covering of a hyperplane.
For a point $P$ in general position, this covering has no extra structure, 
but for exceptional positions of $P$ it can be highly symmetric. 
Such special positions tell us something about $V$ itself, 
and they are the subject of the theory of Galois points which was introduced by H.~ Yoshihara in 1996.

We remark that a projection $\pi_{P}$ from a point $P$ induces an extension of
function fields whose degree is the degree of $\pi_P$.
We call $P$ a \textit{Galois point} for $V$ when this extension is Galois \cite{MY}, \cite{Y-dual}. 
The definition is a bridge between field theory and projective geometry.
It is useful for two reasons.

First, a Galois point induces symmetry. 
Every element of the Galois group acts on $V$ as a birational automorphism preserving 
the projection, so each Galois point supplies an explicit subgroup of 
the birational automorphism group of $V$, in many cases given by matrices.
Therefore, Galois points are an effective way for producing automorphisms and for describing automorphism groups.
Second, Galois points are rigid.
The number of Galois points of $V$ and their relative positions are invariants of $V$ (up to projective equivalence), 
and it is a feature of the theory that this number is small and that the extremal cases determine special varieties. 
For a smooth plane curve, the maximal number of (outer) Galois points is attained precisely by the Fermat curve \cite{Y-dual}.
Moreover, Yoshihara \cite{Y-hyp} gave estimates for the number of Galois points
of a smooth hypersurface, together with the defining equation of a hypersurface attaining the maximum.
Quartic surfaces with a Galois point were studied in \cite{Y-quartic}, \cite{MT1}, \cite{MT2},
and their correspondence with $K3$ surfaces with a non-symplectic automorphism was established.

Galois points have since been studied and generalized by many mathematicians: 
for higher-dimensional centres of projection (Galois lines and Galois subspaces), 
for embeddings of abstract varieties (Galois embeddings), 
and over fields of positive characteristic.
The subject remains very active, and many problems are still open; 
a list of them is maintained by Yoshihara and Fukasawa \cite{YF-list}.

Being Galois is a strong condition, since it requires large symmetry. 
It is natural to relax it and to ask only for some symmetry. 
This is the idea of a quasi-Galois point which was introduced 
by Fukasawa, Miura and Takahashi \cite{FMT1}, \cite{FMT2}.  
For a point $P$, let
\[ G[P] := \{\tau \in \Bir(V) \mid \pi_{P} \circ \tau = \pi_{P} \} \]
be the group of birational automorphisms of $V$ which preserve the projection $\pi_{P}$.  
Its order always divides $\deg \pi_P$, with equality exactly when $P$ is a Galois point. 
In this case, $G[P]$ is nothing but the Galois group above.
The point $P$ is called \textit{quasi-Galois} when $G[P]$ is non-trivial.
Thus, every Galois point is quasi-Galois (but not conversely).
Moreover, one of the useful properties of Galois points (namely, that a point induces an automorphism) is preserved.
Indeed, they were introduced in \cite{FMT1} to study automorphism groups of plane curves, 
and in \cite{FMT2} the number and the arrangement of quasi-Galois points for smooth plane curves were determined.

For a given point, deciding whether it is quasi-Galois is a question
about the birational automorphism group of $V$, which is not easy to control in general. 
However, for smooth quartic surfaces, it was shown that the question can be settled by an elementary computation: 
a point outside $V$ is quasi-Galois if and only if the third polar hypersurface of $V$ 
at that point divides the first one \cite[Main Theorem (2)]{MT3}.  
Here the $k$-th polar hypersurface at $P$ is obtained from 
the defining polynomial $F$ of $V$ by differentiating $k$ times in the direction of $P$.
(We denote its defining polynomial as $D_{P}^{k} F$.)
It is written down at once from $F$ and the coordinates of $P$. 
Thus, a question about birational automorphisms reduces to a divisibility test
between two explicit polynomials.

The purpose of this paper is to show that this phenomenon is not unique to quartic surfaces.
More precisely, for a smooth hypersurface of degree at least 4 in a projective space of arbitrary dimension, 
we determine the group $G[P]$ completely in terms of divisibility relations 
among the polar hypersurfaces at $P$, and provide a criterion of the same shape as \cite[Main Theorem (2)]{MT3}. 

The following is the main theorem of this paper.  
Let us fix the notation.  
For a smooth hypersurface $V$ of degree $d$ and a point $P$, 
we put $\nu_{P} := \deg \pi_{P}$; 
thus $\nu_{P} = d$ if $P \not \in V$, and $\nu_{P} = d-1$ if $P \in V$.  
(For the detailed terminology, refer to Section 2 and beyond.)
\begin{mt}
Let $V : (F = 0)$ be a smooth hypersurface of degree $d$  ($\geq 4$) in $\mathbb{P}^{n}$ ($n\geq 2$), 
and $P$ a point of $\mathbb{P}^{n}$.
The following hold.
\begin{enumerate}
\item  Assume that $P$ is a quasi-Galois point for $V$.  We set
\[ \Lambda_{P} := \frac{D_{P}^{\nu_{P} - 1}F}{D_{P}^{\nu_{P}}F}, \quad
S_{P} := \left \{ i \in \{1, 2, \ldots, \nu_{P} \} \mid \Lambda_{P} \text{ does not divide } D_{P}^{\nu_{P} - i}F \right \},\]
where $\Lambda_{P}$ is a linear form (see Section \ref{phandgp}).
Then $G[P]$ is a cyclic group of order $\gcd S_{P}$.
In particular, the order of $G[P]$ divides $\nu_{P}$.
  
\item A point $P \in \mathbb{P}^{n} \setminus V$ is a quasi-Galois point for $V$ 
if and only if there exists a prime number $p$ dividing $d$ such that
$D_{P}^{d-1}F$ divides $D_{P}^{k} F$ for every $k \in \{1, 2, \ldots, d-1\}$ 
which is not divisible by $p$.
  
\item A point $P \in V$ is a quasi-Galois point for $V$ if and only if 
$D_{P}^{d-1}F$ divides $D_{P}^{d-2}F$ and 
there exists a prime number $p$ dividing $d-1$ such that $\Lambda_{P}$ divides $D_{P}^{k}F$
for every $k \in \{1, 2, \ldots, d-2\}$ which is not divisible by $p$.
\end{enumerate}
\end{mt}

Part (1) gives not only whether a point is quasi-Galois, 
but also the order of the group of symmetries attached to it; 
since a point is Galois exactly when this order equals $\deg \pi_{P}$, 
it yields at the same time a criterion for a point to be a Galois point (Corollary \ref{Galois-ten}).
We remark that (1) is a generalization of \cite[Theorem 2.3]{FMT1}. 
See also \cite[\S 3]{Miura-Takahashi}.
For $d = 4$ and $n = 3$, part (2) recovers the criterion of \cite{MT3} mentioned above.

The hypothesis $d \geq 4$ is essential rather than technical.
It guarantees that every element of $G[P]$ is induced by a projective transformation (Proposition \ref{geneprojective}). 
Every point of a smooth cubic surface is a Galois point, so a criterion would have to accept all of them; 
what the divisibility condition of Main Theorem (3) selects instead is exactly the
Eckardt points, of which there are at most 18 \cite{Eckardt}.

\begin{rem}
(1) Miura and Takahashi \cite[\S3]{Miura-Takahashi} also have proved that 
$G[P]$ is generated by a reflection, hence it is a cyclic group.

(2) It seems that Main Theorem holds for the case $d= 3$ and $P \in \mathbb{P}^{n} \setminus V$ 
because Proposition \ref{geneprojective} holds.
However, in this case, a quasi-Galois point is a Galois point, and 
a general theory of Galois points on hypersurfaces is given in \cite{Y-hyp}.
Therefore, this paper does not treat this case.
\end{rem}

We summarize the contents of this paper. 
Section \ref{Prel} is preliminary.  
After recalling the definition of quasi-Galois points, we show that for $d \geq 4$
every element of $G[P]$ preserves each line through $P$, and we write down the
matrices of such transformations. 
In Section \ref{phandgp}, we introduce polar hypersurfaces, and 
examine their behaviour under a change of coordinates.
Then we prove Main Theorem (1).  
As a consequence, we obtain normal forms of hypersurfaces with a quasi-Galois point (Corollary \ref{normalform}).
Section \ref{criterion} is devoted to the criterion.
We prove Main Theorem (2) and (3), record the corresponding statement for Galois points, 
and see the case of cubic surfaces and Eckardt points.

Throughout this paper, we work over an algebraically closed field $K$ of characteristic zero.

\begin{ack}
This work was supported by JSPS KAKENHI Grant Number JP23K03036.
\end{ack}

\section{Preliminaries}\label{Prel}
Let $V$ be a smooth hypersurface in $\mathbb{P}^{n}$.
For a point $P \in \mathbb{P}^{n}$, 
we consider a projection $\pi_{P}: V \dashrightarrow \mathbb{P}^{n-1}$ from $P$,
where $\mathbb{P}^{n-1}$ is a hyperplane in $\mathbb{P}^{n}$ which does not contain $P$.
Let $ \Bir (V) $ be the birational automorphism group of $V$, and put $G[P]:=\{ \tau \in \Bir (V)  \mid \pi_{P} \circ \tau = \pi_{P} \}$.
If the order of $G[P]$ satisfies $|G[P]| \geq 2$ (resp. $=\deg \pi_{P}$) then $P$ is called \textit{quasi-Galois} (resp. \textit{Galois}).

We also write $\pi_{P}:  \mathbb{P}^{n} \setminus \{P\} \to \mathbb{P}^{n-1}$ for the projection from $P$.
In the following, we assume $n \geq 2$ and $d := \deg V \geq 4$ unless otherwise stated.
This assumption is essential, as we shall see in Remark \ref{cubic} and the second half of Section \ref{criterion}.

\begin{prop}(\cite[Theorem 1.6]{Miura-Takahashi})\label{geneprojective}
Let $V$ be a smooth hypersurface of degree $d$  ($\geq 4$) in $\mathbb{P}^{n}$ with a quasi-Galois point $P$.
If $\tau \in G[P]$ then there exists a unique projective transformation $T \in \PGL(n+1, K)$
such that $T(V)=V$ and $T_{|V}=\tau$.
\end{prop}

\begin{rem}\label{cubic}
If $d= 3$ and $P\in V$ then Proposition \ref{geneprojective} does not hold.
For example, let $V$ be a smooth cubic surface and $K(V)$ the function field of $V$.
For a point $P \in V$, a projection $\pi_{P}$ induces the extension 
$K(V)/\pi_{P}^{\ast}K(\mathbb{P}^{2})$ of function fields.
Since $\deg \pi_{P}=2$, the extension is Galois (i.e., $P$ is a Galois point for $V$).
In this case, $G[P]$ is the Galois group of this extension, so $|G[P]|=2$.

We consider the smooth cubic surface 
$V:X_{0}^{2}F_{1}(X_{1}, X_{2}, X_{3})+X_{0}F_{2}(X_{1}, X_{2}, X_{3})+F_{3}(X_{1}, X_{2}, X_{3})=0$
such that $F_{1}$ does not divide $F_{2}$, and $P=[1:0:0:0]$.
Here $F_{i}$ is a form of degree $i$ in $X_{1}$, $X_{2}$, $X_{3}$.
Note that $F_{1} \neq 0$ because $V$ is smooth at $P$.
Since $\pi_{P}$ is given by $[X_{0}: X_{1}: X_{2}: X_{3}] \mapsto [X_{1}: X_{2}: X_{3}]$,
if we take 
\[ \tau: [X_{0}: X_{1}: X_{2}: X_{3}] \mapsto \left[-X_{0}-\frac{F_{2}}{F_{1}}:X_{1}: X_{2}: X_{3} \right]\]
then it is a birational automorphism which satisfies $\pi_{P} \circ \tau = \pi_{P}$.
Since $F_{1}$ does not divide $F_{2}$, the rational function $F_{2}/F_{1}$ is not a linear form.
Hence $\tau$ is not a projective transformation.
See also \cite{Miura}.
\end{rem}

\begin{lem}\label{quasi-line}
Let $V$ be a smooth hypersurface of degree $d$  ($\geq 4$) in $\mathbb{P}^{n}$, 
$P$ a quasi-Galois point for $V$.
Then every $\tau \in  G[P]$ preserves each line through $P$.
That is, if $Q\in\mathbb{P}^{n}$ and $Q\neq P$, then 
 the line $\overline{PQ}$ passing through $P$ and $Q$ satisfies $\tau(\overline{PQ})=\overline{PQ}$.
\end{lem}

\begin{proof}
We remark that $\tau$ is a projective transformation of $\mathbb{P}^{n}$ by Proposition \ref{geneprojective}. 
We may choose coordinates such that $P=[1:0:\dots :0]$ and 
$\pi_P([X_{0}:X_{1}:\dots :X_{n}])=[X_{1}:\dots :X_{n}]$.
Write
\[ \tau([X_{0}:X_{1}:\dots :X_{n}])=[L_{0}:L_{1}:\dots :L_{n}],\]
where the $L_{i}:=L_{i}(X_{0},X_{1},\dots ,X_{n})$ are linear forms. 
Since $\pi_{P}\circ \tau=\pi_{P}$ holds on a dense open set $U=V\setminus \{ P, \tau^{-1}(P) \}$ of $V$, 
we have $[L_{1}:L_{2}: \dots :L_{n}]=[X_{1}:\dots :X_{n}]$ at every point on $U$.
Hence two vectors $(L_{1}, \dots , L_{n})$ and $(X_{1}, \dots , X_{n})$ 
are linearly dependent on $U$, so all their $2\times2$ minors
 \[ M_{ij}:=L_{i}X_{j}-L_{j}X_{i} \quad (1 \leq i,  j \leq n) \]
vanish on $U$, and therefore they also vanish on $V=\overline{U}$.
 
Let $F$ be the defining polynomial of $V$.
Since $V$ is a smooth hypersurface with $n \geq 2$, the polynomial $F$ is irreducible.
As $\deg F = d \geq 4$, no non-zero polynomial of degree at most 2 vanishes identically on $V$.
Thus each $M_{ij}$ ($1 \leq i < j \leq n$) is the zero polynomial.
Fix $j$ with $1 \leq j \leq n$ and choose $i \neq j$.
From $L_{i} X_{j} = L_{j} X_{i}$ and unique factorization in the polynomial ring $K[X_{0}, X_{1}, \dots , X_{n}]$, 
we obtain $X_{j} \mid L_{j}$, so that $L_{j} = c_{j} X_{j}$ for some constant $c_{j}$.
Substituting this into $L_{i} X_{j} = L_{j} X_{i}$ yields $c_{i} = c_{j}$.
Moreover since $\tau$ is invertible, 
there exists a non-zero constant $c$ such that $(L_{1}, \dots , L_{n})=c(X_{1}, \dots , X_{n})$
i.e., the matrix
\[ A=\begin{pmatrix} a_{00} & a_{01} & \cdots & a_{0n}\\
0 & c & & \\
\vdots & & \ddots & \\
0 & & & c \end{pmatrix}\]
represents $\tau$. 
Since $\det A=a_{00}c^{n}\neq 0$, we have $a_{00}\neq 0$ and $c\neq 0$.
Thus $\pi_{P}\circ \tau=\pi_{P}$ holds on $\mathbb{P}^{n}\setminus \{P\}$.
Since $a_{00}\neq 0$, we have $\tau(P) = P$.
Therefore $\tau$ preserves each fiber of $\pi_{P}$, 
and the closure of each fiber is a line through $P$. 
Hence $\tau(\overline{PQ})=\overline{PQ}$ for every $Q\neq P$.
\end{proof}

\begin{lem}\label{tau-no-katachi}
Put $P=[1:0:\dots:0]$.
A projective transformation $\tau \in \PGL(n+1, K)$ satisfies $\pi_{P} \circ \tau=\pi_{P}$
if and only if $\tau$ is of the form
\[\tau_{\lambda, \ell}: [X_{0} : X_{1} : \dots : X_{n}]\mapsto
[\lambda X_{0}+\ell(X_{1}, X_{2}, \dots , X_{n}) : X_{1} : \dots : X_{n}] \]
equivalently
\[  \tau_{\lambda, \ell}^{\ast} (X_{0})= \lambda X_{0}+\ell(X_{1}, X_{2}, \dots , X_{n}),
\quad \tau_{\lambda, \ell}^{\ast}(X_{i})=X_{i} \ (i\geq1) \]
where $\lambda \in K^{\times}$ and $\ell$ is a linear form.
\end{lem}
\begin{proof}
Let $A = (a_{ij}) \in \GL(n+1,K)$ represent $\tau$.
The condition $\pi_{P} \circ \tau=\pi_{P}$ on $\mathbb{P}^{n}\setminus \{P\}$ means
\[  \left[ \sum_{j} a_{1j}X_{j} : \dots : \sum_{j} a_{nj}X_{j} \right ] = [X_{1} : \dots : X_{n}] \]
as rational maps, i.e., the two vectors are proportional as vectors of linear forms.
Comparing coefficients, we get $a_{i0} = 0$ and $a_{ij} = c\delta_{ij}$ 
for $1 \leq i, j \leq n$ with some $c \neq 0$. 
Here $\delta_{ij}$ is the Kronecker delta.

Dividing $A$ by $c$, we have the stated form with 
$\lambda = a_{00}/c$ and  $\ell = \sum_{j \geq 1}(a_{0j}/c)X_{j}$.
We remark that $\lambda \neq 0$ because $A$ is invertible.
The converse is obvious.
\end{proof}

\section{Polar hypersurfaces and $G[P]$}\label{phandgp}

Let $F$ be the defining polynomial of $V$ of degree $d$.
For a point $P:=[p_{0} : p_{1}: \dots :p_{n}] \in \mathbb{P}^{n}$, 
we put 
\[ D_{P}^{k}F=\sum_{i_{0}+i_{1}+\dots + i_{n}=k}
 \frac{k! \cdot \left( p_{0}^{i_{0}} p_{1}^{i_{1}} \dots  p_{n}^{i_{n}} \right )}
 {i_{0}!  i_{1}! \dots  i_{n}!}
\frac{\partial^{k} F}{\partial X_{0}^{i_{0}} \partial X_{1}^{i_{1}}  \dots \partial X_{n}^{i_{n}}}.\]
We call $D_{P}^{k}F=0$ the \textit{$k$-th polar hypersurface} of $V$ at $P$ when 
the polynomial $D_{P}^{k}F$ is not a constant.
Note that $D_{P}^{k}F$ depends on the choice of a representative of $P$ only up to
a non-zero scalar multiple.
This is harmless because we only use vanishing and divisibility of $D_{P}^{k}F$. 
Note also that $D_{P}^{k}F = D_{P}(D_{P}^{k-1} F)$.

Let $m_{P}$ be the multiplicity of $V$ at $P$ where we set $m_{P} = 0$ if $P$ is not on $V$, 
and put $\nu_{P}=d-m_{P}$.
We note that $\deg \pi_{P} = d - m_{P} = \nu_{P}$.
Indeed, a general line through $P$ meets $V$ in $d - m_{P}$ points other than $P$.
Since $V$ is smooth, if $P \in V$ (resp. $\not \in V$) holds then we have $\nu_{P}=d-1$ (resp. $d$).

\begin{lem}\label{polar-lin-equ}
Let $\varphi_{A}: \mathbb{P}^{n}\to \mathbb{P}^{n}, [x] \mapsto [Ax]$ be a projective transformation 
given by a matrix $A=(a_{ij}) \in \GL (n+1, K)$.
We put $F^{A}:=F\circ A$ and
 \[ (F\circ A)(X_{0},\dots, X_{n}):=F \left ( \sum_{j} a_{0j}X_{j}, \dots, \sum_{j} a_{nj}X_{j} \right ). \]
Then $V^{A}:=(F^{A}=0)=\varphi_{A}^{-1}(V)$ and $\varphi_{A}^{-1}(P)=[A^{-1}P]$.
The following hold:
\begin{enumerate}
\item For any $P \in \mathbb{P}^{n}$ and $k \geq 0$, 
$D^{k}_{A^{-1}P}\left( F^{A} \right )=\left ( D_P^{k} F \right)\circ A$ holds.
\item Put $\nu_Q(W):=\deg W - m_{Q}(W)$. 
Then $\nu_{A^{-1}P}(V^{A})=\nu_{P}(V)$ holds.
Moreover $G$ divides $H$ if and only if $G\circ A$ divides $H \circ A$ for all forms $G, H$.
\end{enumerate}
\end{lem}

\begin{proof}
(1) For a form $G$ and a vector $Q=(q_{0}, q_{1}, \dots , q_{n})$, we have
\[ D_{Q}G(x)=\sum_{i} q_{i}\frac{\partial }{\partial X_{i}}G(x)=\frac{d}{dt}G(x+tQ) \big|_{t=0}. \]
We put $G=F\circ A$ and $Q=A^{-1}P$.
Then we obtain
\begin{align*}
D_{A^{-1}P}\left( F\circ A \right) (x) 
&=\frac{d}{dt}F\left( A(x+tA^{-1}P) \right) \big|_{t=0} \\
&=\frac{d}{dt}F\left(Ax+tP \right ) \big|_{t=0} \\
&=(D_{P}F)(Ax),
\end{align*}
hence $D_{A^{-1}P}\circ (- \circ A)=(-\circ A)\circ D_{P}$ as operators on $K[X_{0}, \dots , X_{n}]$.
Since $D_{P}^{k} F = D_{P}(D_{P}^{k-1} F)$, applying this $k$ times gives the claim.

\medskip

(2) Since the map $G\mapsto G\circ A$ is a degree-preserving ring automorphism of
$K[X_{0},\dots,X_{n}]$ (with inverse $G\mapsto G\circ A^{-1}$), 
it preserves both the property of being zero and divisibility. 
Together with (1), this gives the invariance of $\nu_{P}$ and the stated equivalence of the divisibility conditions.
\end{proof}

\begin{prop}\label{divide1}
Let $V$ be a smooth hypersurface of degree $d$  ($\geq 4$) in $\mathbb{P}^{n}$.
We put $P=[1:0:\dots :0]$. 
If $\tau =\tau_{\lambda, \ell} \neq id$ preserves $V$, i.e., $\tau^{\ast}F=cF$ ($c \in K^{\times}$),
then $\lambda \neq 1$ and $D_{P}^{\nu_{P}}F$ divides $D_{P}^{\nu_{P}-1}F$.
\end{prop}
\begin{proof}
Put 
\[ F(X_{0}, X_{1}, \dots , X_{n})=\sum_{i=0}^{\nu_{P}} C_{i}(X_{1}, \dots , X_{n})\,X_{0}^{\nu_{P} - i}. \]
Here $C_{0} \neq 0$ by the definition of $m_{P}$ ($=d-\nu_{P}$), and each 
$C_{i}$ is either zero or homogeneous of degree $d-\nu_{P}+i$.
Since $V$ is smooth, we have $m_{P} \leq 1$, hence $\nu_{P} \geq d-1 \geq 3$.
Then we have
\begin{align*}
D_{P}^{k}F &=\sum_{i_{0}+i_{1}+\dots + i_{n}=k}
 \frac{k! \cdot \left( 1^{i_{0}} 0^{i_{1}} \dots  0^{i_{n}} \right )}
 {i_{0}!  i_{1}! \dots  i_{n}!}
\frac{\partial^{k} F}{\partial X_{0}^{i_{0}} \partial X_{1}^{i_{1}} \dots \partial X_{n}^{i_{n}}}\\
&=\frac{\partial^{k} F}{\partial X_{0}^{k}}\\
&=\sum_{i=0}^{\nu_{P}-k}C_{i}(X_{1}, \dots , X_{n})\frac{(\nu_{P} - i)!}{(\nu_{P} - i - k)!}X_{0}^{\nu_{P}-i-k}.
\end{align*}
In particular,
\[D_{P}^{\nu_{P}-1}F =(\nu_{P}-1)! \left( \nu_{P} C_{0}(X_{1}, \dots , X_{n})X_{0}+C_{1}(X_{1}, \dots , X_{n}) \right)\]
and 
\[ D_{P}^{\nu_{P}}F=\nu_{P} !  C_{0}(X_{1}, \dots , X_{n})\] hold.
Thus $D_{P}^{\nu_{P}}F \mid D_{P}^{\nu_{P}-1}F$ if and only if $C_{0} \mid C_{1}$.

We compare the coefficients of $X_{0}^{\nu_{P}-k}$ in the following:
\begin{align*}
\tau^{\ast}F&=F(\lambda X_{0}+\ell (X_{1}, \dots , X_{n}), X_{1}, \dots , X_{n}) \\
&=\sum_{i=0}^{\nu_{P}}C_{i}(X_{1}, \dots , X_{n}) (\lambda X_{0}+\ell)^{\nu_{P} - i}\\
&=\sum_{i=0}^{\nu_{P}}C_{i} \left( \sum_{t=0}^{\nu_{P}-i}\binom{\nu_{P} - i}{t} \lambda^{\nu_{P}-i-t} \ell^{t}X_{0}^{\nu_{P}-i-t} \right),
\end{align*}
hence we have
\[ c C_{k}=\lambda^{\nu_{P}-k}\sum_{i=0}^{k} C_{i}\binom{\nu_{P} - i}{k-i} \ell^{k-i}.\]
We obtain $cC_{0}=\lambda^{\nu_{P}}C_{0}$ from the case $k=0$.
Since $C_{0}\neq 0$, we have $c=\lambda^{\nu_{P}}$.
Moreover, we obtain $cC_{1}=\lambda^{\nu_{P}-1} \nu_{P} \ell C_{0}+\lambda^{\nu_{P}-1}C_{1}$ from the case of $k=1$, 
hence $\nu_{P}\ell C_{0}=(\lambda-1)C_{1}$ holds.

If $\lambda=1$ then we have $\nu_{P}\ell C_{0}=0$.
Since $C_{0}\neq 0$ and $\nu_{P} \geq 1$ hold, we have $\ell=0$.
This implies that $\tau =\tau_{1, 0}=id$.
This contradicts the assumption, and we obtain $C_{1}=\nu_{P}\ell C_{0}/(\lambda-1)$.
Since $\nu_{P} / (\lambda - 1)$ is a non-zero constant and $\ell$ is a linear form, $C_{0}$ divides $C_{1}$.
Thus $D_{P}^{\nu_{P}}F$ divides $D_{P}^{\nu_{P}-1}F$.
\end{proof}

\begin{cor}\label{3-3}
Let $V$ be a smooth hypersurface of degree $d$ ($\geq 4$) in $\mathbb{P}^{n}$ and $P \in \mathbb{P}^{n}$.
If $D_{P}^{\nu_{P}}F$ does not divide $D_{P}^{\nu_{P}-1}F$, then $G[P]$ is trivial.
In particular, $P$ is not a quasi-Galois point for $V$.
\end{cor}
\begin{proof}
Suppose $G[P]$ is not trivial, so that $P$ is a quasi-Galois point.
Take $\tau \in G[P]$ with $\tau \neq id$. 
By Lemma \ref{polar-lin-equ}, we may assume without loss of generality that $P = [1:0:\dots:0]$.
By Proposition \ref{geneprojective}, 
$\tau$ is the restriction of a projective transformation of $\mathbb{P}^{n}$ preserving $V$, 
which we also denote by $\tau$.
By Lemma \ref{quasi-line}, $\pi_{P}\circ \tau=\pi_{P}$ holds on $\mathbb{P}^{n}\setminus\{P\}$, not only on $V$.
Hence we have $\tau = \tau_{\lambda, \ell}$ by Lemma \ref{tau-no-katachi}.
Proposition \ref{divide1} shows that $D_{P}^{\nu_{P}}F$ divides $D_{P}^{\nu_{P}-1}F$.
This is exactly the contrapositive of the assertion.
\end{proof}

We assume that $D_{P}^{\nu_{P}}F$ divides $D_{P}^{\nu_{P}-1}F$, equivalently $C_{0} \mid C_{1}$.
Since $\deg C_{1}-\deg C_{0}=1$, the quotient $C_{1}/C_{0}$ is a linear form (possibly zero) in $X_{1}, \dots ,X_{n}$.
Therefore
\[ Y_{0}=\Lambda_{P}:=\frac{D_{P}^{\nu_{P}-1}F}{D_{P}^{\nu_{P}}F}=X_{0}+\frac{C_{1}}{\nu_{P} C_{0}} \]
is a linear form.
Thus $(Y_{0}, X_{1}, \dots , X_{n})$ is a system of homogeneous coordinates on $\mathbb{P}^{n}$.
In the coordinates $(Y_{0}, X_{1}, \dots , X_{n})$, we can write 
\[ F(Y_{0}, X_{1}, \dots , X_{n})=\sum_{i=0}^{\nu_{P}} A_{i}(X_{1}, \dots , X_{n})\,Y_{0}^{\nu_{P} - i} \]
with $A_{0}=C_{0}$ and  $A_{1}=0$.
Note that the coordinate change $Y_{0} = \Lambda_{P}$ does not depend on $\tau$.
For any $\tau = \tau_{\lambda,\ell} \in G[P]$, 
since $\tau^{\ast}$ acts trivially on $(X_{1}, X_{2}, \dots , X_{n})$
and $\ell=(\lambda-1)C_{1}/(\nu_{P} C_{0})$ holds by Proposition \ref{divide1}, 
we have 
\begin{align*}
\tau^{\ast}(Y_{0}) &=\tau^{\ast}(X_{0})+\frac{C_{1}}{\nu_{P} C_{0}}\\
&=\lambda X_{0}+\ell + \frac{C_{1}}{\nu_{P} C_{0}}\\
&=\lambda \left( Y_{0}-\frac{C_{1}}{\nu_{P} C_{0}} \right )+\frac{(\lambda-1)C_{1}}{\nu_{P} C_{0}}+\frac{C_{1}}{\nu_{P} C_{0}}\\
&=\lambda Y_{0}.
\end{align*}
Hence every element of $G[P]$ is of the form
$Y_{0} \mapsto \lambda Y_{0}$, $X_{i} \mapsto X_{i}$ ($i \geq 1$).
Hereafter, we write $X_{0}$ for $Y_{0}$.
Thus we may  
assume $C_{1}=0$ for $F(X_{0}, X_{1}, \dots , X_{n})=\sum_{i=0}^{\nu_{P}} C_{i}(X_{1}, \dots , X_{n})\,X_{0}^{\nu_{P} - i}$,
and $\Lambda_{P} = X_{0}$.

\begin{thm}\label{ctnomoto1}
Let $V:(F=0)$ be a smooth hypersurface of degree $d$ ($ \geq 4$) in $\mathbb{P}^{n}$, 
and $P$ a quasi-Galois point for $V$.
We set $\Lambda_{P}=D_{P}^{\nu_{P}-1}F/D_{P}^{\nu_{P}}F$ and
$S_{P}:=\left \{ i\in \{1, 2, \dots,  \nu_{P} \} \mid \Lambda_{P} \text{ does not divide } D_{P}^{\nu_{P}-i}F \right \}$.
Then $G[P]$ is a cyclic group of order $e_{P}=\gcd S_{P}$. 
In particular, $e_{P}$ divides $\nu_{P}$.
\end{thm}
\begin{proof}
By the above argument, we may assume that $\tau \in G[P]\subset \{ \tau_{\lambda, \ell} \}$ satisfies 
$X_{0} \mapsto \lambda X_{0}$ and $X_{i} \mapsto X_{i}$.
We remark  
\[ \tau^{\ast}F(X_{0}, X_{1}, \dots , X_{n} )=\sum_{i=0}^{\nu_{P}}C_{i}(X_{1}, \dots , X_{n} )\lambda^{\nu_{P}-i} X_{0}^{\nu_{P}-i}. \]
Since $C_0 \neq 0$, comparing the coefficients of $X_{0}^{\nu_{P}}$ 
shows that $\tau^{\ast} F = c F$ implies $c = \lambda^{\nu_{P}}$. 
Thus $\tau^{\ast}F=\lambda^{\nu_{P}}F$ holds if and only if $\lambda^{i}=1$ for every $i$ which satisfies $C_{i} \neq 0$.
Hence $G[P]$ is a cyclic group of order $e_{P}'$ where
$e_{P}' =\gcd \left \{ i\in \{1, 2, \dots,  \nu_{P} \} \mid C_{i} \neq 0 \right \}$.
Note that $C_{\nu_P} = F|_{X_{0} = 0}\neq 0$.
If not so,  $X_{0}$ ($= \Lambda_{P}$) would divide $F$.
This contradicts the irreducibility of $F$.
Hence $e_{P}'$ divides $\nu_{P}$.

We recall that $\Lambda_{P}=X_{0}$ in our coordinates, and
\[ D_{P}^{k}F =\sum_{i=0}^{\nu_{P} -k}C_{i}(X_{1}, \dots , X_{n})\frac{(\nu_{P} - i)!}{(\nu_{P} - i - k)!}X_{0}^{\nu_{P}-i-k},\]
in particular $C_{i}=\frac{1}{(\nu_{P} - i)!} \left( D_{P}^{\nu_{P}-i}F \right) \Big|_{X_{0}=0}$ holds.
Therefore we have $e_{P}=e_{P}'$.
\end{proof}

\begin{cor}\label{normalform}
Let $V:(F=0)$ be a smooth hypersurface of degree $d$ ($ \geq 4$) in $\mathbb{P}^{n}$, 
$P$ a quasi-Galois point for $V$, and $e:=|G[P]|\geq 2$.
After a suitable change of homogeneous coordinates with $P=[1:0: \dots :0]$
and up to a non-zero constant multiple, 
$F$ is given by the following:
\begin{enumerate}
\item If $P\notin V$, then
$F=X_{0}^{d}+C_{e}X_0^{d-e}+C_{2e}X_{0}^{d-2e}+\cdots+C_{d}$,
\item If $P\in V$, then
$F=X_1X_{0}^{d-1}+C_{e}X_{0}^{d-1-e}+C_{2e}X_{0}^{d-1-2e}+\cdots+C_{d-1}$.
\end{enumerate}
Here each $C_{i}$ is either zero or a form of degree $d-\nu_{P}+i$ in $X_{1}, \dots , X_{n}$, 
and $C_{0}=1$ if $P\not \in V$, $C_{0}=X_{1}$ if $P\in V$. 
\end{cor}
\begin{proof}
We take the coordinates in the proof of Theorem \ref{ctnomoto1}.
Then we may assume that $\Lambda_{P}=X_{0}$ and 
$S_P=\{i \in\{1, 2, \dots,\nu_{P}\} \mid C_{i}\neq 0\}$.
Since $e=\gcd S_{P}$ divides $\nu_P$, we have $C_{i}=0$ unless $e\mid i$.
The form $C_{0}\neq 0$ is a constant if $P\not \in V$ and a linear form if $P\in V$.
Thus it is normalized by a constant multiple of $F$ or by a linear change of $X_1,\dots,X_n$, respectively.
\end{proof}

\section{A criterion}\label{criterion}
In this section, 
we provide a criterion for a given point to be a quasi-Galois point for a given smooth hypersurface.
Theorem \ref{ctnomoto1} yields the following proposition.

\begin{prop}\label{c-qgp}
Let $V:(F=0)$ be a smooth hypersurface of degree $d \geq 4$ in $\mathbb{P}^{n}$.
\begin{enumerate}
\item A point $P \in \mathbb{P}^{n} \setminus V$ is a quasi-Galois point for $V$ 
if and only if there is a prime number $p\mid d$ with
$D_{P}^{d-1}F \mid D_{P}^{k}F$ for all $k \in \{1, 2, \dots , d-1\}$ with $p \nmid k$.
\item A point $P \in V$ is a quasi-Galois point for $V$ 
if and only if $D_{P}^{d-1}F$ divides $D_{P}^{d-2}F$ and
there is a prime number $p\mid d-1$ with
$\Lambda_{P} (=D_{P}^{d-2}F/D_{P}^{d-1}F) \mid D_{P}^{k}F$ for all $k \in \{1, 2, \dots , d-2\}$ with $p \nmid k$.
\end{enumerate}
\end{prop}

\begin{proof}
(1) We remark that $\nu_{P}=d$ and $D_{P}^{d}F=d! F(P) \neq 0$ is a constant.
Thus $\Lambda_{P}(=D_{P}^{d-1}F/D_{P}^{d}F) \mid D_{P}^{k}F$ is equivalent to $D_{P}^{d-1}F \mid D_{P}^{k}F$, 
so that
\[ S_{P}=\left \{ i\in \{1, 2, \dots,  \nu_{P} \} \mid D_{P}^{d-1}F \text{ does not divide } D_{P}^{\nu_{P}-i}F \right \}. \]
Note that $d \in S_P$ because $D_P^0F = F$ is irreducible of degree $d \geq 4$.

If $P$ is a quasi-Galois point for $V$ then $G[P]$ is a cyclic group of order 
$e_{P}=\gcd S_{P} \geq 2$ by Theorem \ref{ctnomoto1}.
Conversely, since $D_P^{d}F$ is a constant,  if $e := \gcd S_{P} \geq 2$ 
then we may take coordinates such that 
$P= [1: 0 : \cdots : 0]$ and $\Lambda_{P}= X_{0}$ as in Section \ref{phandgp}.
Then we have $e \mid i$ whenever $C_{i} \neq 0$ (see also the proof of Theorem \ref{ctnomoto1}).
Thus the transformation
$X_{0} \mapsto \zeta_{e} X_{0}$, $X_{i} \mapsto X_{i}$ $(i \ge 1)$ preserves $F$,  
and gives a non-trivial element of $G[P]$.
Here $\zeta_{e}$ is a primitive $e$-th root of unity.

Hence $P$ is a quasi-Galois point if and only if $e_{P} \geq 2$, i.e.,
some prime number $p$ divides every element of $S_{P}$.
Since $d\in S_{P}$ holds, such a $p$ necessarily divides $d$.
Thus $P$ is a quasi-Galois point if and only if 
there is a prime $p \mid d$ dividing every element of $S_{P}$.

We rewrite the last condition. 
For a prime $p \mid d$, 
\begin{align*}
p \mid i \text{\ for all } i \in S_{P}
&\Leftrightarrow D_{P}^{d-1}F \mid D_{P}^{d-i}F \text{\ for all } i \in \{ 1, \dots , d \} \text{\ with } p \nmid i \\
&\Leftrightarrow D_{P}^{d-1}F \mid D_{P}^{k}F \text{\ for all } k \in \{ 0, 1, \dots , d-1 \} \text{\ with } p \nmid k.
\end{align*}
The first equivalence is just the contrapositive of the definition of $S_{P}$.
For the second, we put $k=d-i$. 
Since $p \mid d$ holds, we have $p \nmid (d-k)$ if and only if $p \nmid k$. 
Moreover, $k = 0$ does not satisfy $p \nmid k$.
This proves (1).

\medskip

(2) Since $P$ is a smooth point of $V$, $\nu_{P}=d-1$ holds and 
$\Lambda_{P} =D_{P}^{d-2}F/D_{P}^{d-1}F$.
The rest follows by the same argument as in (1).
\end{proof}

\begin{cor}\label{Galois-ten}
Let $V:(F=0)$ be a smooth hypersurface of degree $d \geq 4$ in $\mathbb{P}^{n}$.
A point $P \in \mathbb{P}^{n}$ is a Galois point for $V$
if and only if $D_{P}^{\nu_{P}}F$ divides $D_{P}^{\nu_{P}-1}F$, and
$\Lambda_{P} \mid D_{P}^{k}F$ for all $k \in \{1, 2, \dots , \nu_{P}-1\}$.
\end{cor}
\begin{proof}
We first show that $P$ is quasi-Galois under either assumption.
If $P$ is Galois, this is clear. 
Moreover, $D_{P}^{\nu_{P}}F$ divides $D_{P}^{\nu_{P}-1}F$ by Corollary \ref{3-3}.
Conversely, assume the conditions. 
We remark that there is a prime number $p$ dividing $\nu_{P}\geq 3$.
If $P\notin V$ holds then $D_{P}^{d}F$ is a non-zero constant.
This implies that $\Lambda_{P}\mid D_{P}^{k}F$ is equivalent to $D_{P}^{d-1}F\mid D_{P}^{k}F$.
Hence, in both cases $P\notin V$ and $P\in V$, the conditions of Proposition \ref{c-qgp} hold for $p$, and $P$ is quasi-Galois.

Thus $G[P]$ is a cyclic group of order $e_{P}=\gcd S_{P}$ by Theorem \ref{ctnomoto1},
and $P$ is Galois if and only if $e_{P}=\deg \pi_{P}=\nu_{P}$.
Since $\nu_{P}\in S_{P}$ holds (see the proof of Theorem \ref{ctnomoto1}), 
we have $e_{P}=\nu_{P}$ if and only if $S_{P}=\{\nu_{P}\}$,
i.e., $\Lambda_{P}$ divides $D_{P}^{\nu_{P}-i}F$ for every $i\in\{1,\dots,\nu_{P}-1\}$.
Substituting $k=\nu_{P}-i$ gives the assertion.
\end{proof}

In this paper, we assume $d \geq 4$.
The assumption is essential: 
it implies that every element of $G[P]$ is a projective transformation (Proposition \ref{geneprojective}).
We now examine what happens for $d = 3$.

\begin{lem}\label{multg3}
Let $V:(F=0)$ be a smooth hypersurface of degree $d$ ($\geq 3$) in $\mathbb{P}^{n}$, and
$T_{P}V$ the tangent space of $V$ at $P \in V$ 
(that is, the embedded tangent space, a hyperplane in $\mathbb{P}^{n}$).
Then $D_{P}^{d-1}F$ divides $D_{P}^{d-2}F$ if and only if  the multiplicity 
$m_{P}(V \cap T_{P}V)$ of $V \cap T_{P}V$ at $P$ is at least 3.
\end{lem}
\begin{proof}
We may assume $P=[1:0:\dots :0]$ by Lemma \ref{polar-lin-equ}.
In the affine chart $X_{0} = 1$ with affine coordinates $x=(x_{1}, \dots, x_{n})$,
the point $P$ is the origin, and we expand
$f(x):=F(1, x)=A_{1}(x)+A_{2}(x)+ \dots +A_{d}(x)$. 
Here each $A_{i}$ is of homogeneous degree $i$, and $A_{0}=0$ because $P \in V$.
In this case, it is easy to see that $D_{P}^{d-1}F=(d-1)! A_{1}$ and 
$D_{P}^{d-2}F=(d-2)!((d-1)A_{1}X_{0}+A_{2})$
(see also the computation in the proof of Proposition \ref{divide1}),
where $A_{1}$ and $A_{2}$ are regarded as forms in $X_{1}, \dots, X_{n}$.

We remark that $T_{P}V$ is given by $\{A_{1}=0\}$ and 
$V \cap T_{P}V$ is a hypersurface in $T_{P}V (=\mathbb{P}^{n-1})$.
Since the multiplicity of a hypersurface at a point is the order of vanishing of its local equation,
we have  $m_{P}(V \cap T_{P}V)=\min \left\{ j \mid A_{j} |_{(A_{1}=0)} \neq 0 \right \} \geq 2$.
The inequality holds because $A_{1}|_{(A_{1} = 0)} = 0$.
Thus $m_{P}(V \cap T_{P}V) \geq 3$ is equivalent to $A_{1} \mid A_{2}$,
hence  $D_{P}^{d-1}F \mid D_{P}^{d-2}F$.
\end{proof}

\begin{rem}
Lemma \ref{multg3} does not require the assumption $d \geq 4$.
\end{rem}

Let $V:(F=0)$ be a smooth cubic surface.
As noted in Remark \ref{cubic}, each point $P \in V$ is (quasi-)Galois.
We formally apply Proposition \ref{c-qgp} (2), although its proof requires $d \geq 4$.

Here $\nu_{P}=d-1= 2$, so the only prime $p$ which satisfies $p \mid \nu_{P}$ is $p = 2$.
The second condition concerns $k$ in $\{1, \dots, d-2\} = \{1\}$ with $2 \nmid k$, i.e., only $k = 1$.
However $\Lambda_{P} \mid D_{P}^{1}F$ holds automatically 
because $D_P^{1}F =\Lambda_{P}D_{P}^{2}F$. 
Hence Proposition \ref{c-qgp} (2) reduces to  the single condition $D_{P}^{2}F \mid D_{P}F$.
This is equivalent to $m_{P}(V \cap T_{P} V) \geq 3$ by Lemma \ref{multg3}.
Moreover since $m_{P}(V \cap T_{P} V) \leq d=3$, we have $m_{P}(V \cap T_{P} V)=3$.
Thus, the formal criterion implies that every point of $V$ satisfies $m_{P}(V \cap T_{P} V)=3$.
In general, that is not correct.

Points satisfying $m_{P}(V \cap T_{P} V)=3$ are called \textit{Eckardt points}, 
and it is known that there are at most 18 such points \cite[\S 4--6]{Eckardt}.
Thus Proposition \ref{c-qgp} (2) identifies Eckardt points but cannot identify Galois points in the case of $d=3$.
The reason is that Proposition \ref{geneprojective} fails for $d = 3$ (Remark \ref{cubic}), i.e.,
an element of $G[P]$ need not be a projective transformation.

\begin{ex}\label{cubic-Fermat}
Let $V$ be a smooth cubic surface given by $F:=X_{0}^{3} + X_{1}^{3} + X_{2}^{3} + X_{3}^{3}$.
We put $P=[1:-1:0:0]$ and $Q=[1:c:1:1]$ ($c^{3}=-3$) which are (quasi-)Galois points.

Since $D_{P}F=3X_{0}^{2}-3X_{1}^{2}$ and $D_{P}^{2}F=6X_{0}+6X_{1}$ hold, $D_{P}^{2}F$ divides $D_{P}F$.
Thus $P$ is an Eckardt point.
On the other hand, since $D_{Q}F=3(X_{0}^{2}+cX_{1}^{2}+X_{2}^{2}+X_{3}^{2})$ and 
$D_{Q}^{2}F=6(X_{0}+c^{2}X_{1}+X_{2}+X_{3})$ hold, $D_{Q}^{2}F$ does not divide $D_{Q}F$.
Thus $Q$ is not an Eckardt point.
\end{ex}

\begin{AID}
During the research and preparation of this paper, the author used Claude (Anthropic). 
Claude assisted with concrete calculations for verification, 
identified potentially relevant literature, and helped with English-language revisions. 
However, all statements in this work, as well as their proofs, are due to the author, 
who takes full responsibility for the content of the publication.
\end{AID}


\begin{thebibliography}{10}
\bibitem{Eckardt}
F. E.~Eckardt, 
Ueber diejenigen Fl\"{a}chen dritten Grades, auf denen sich drei gerade Linien in einem Punkte schneiden,
Math. Ann. \textbf{10} (1876), 227--272.

\bibitem{FMT1}
S.~Fukasawa, K.~Miura, T.~Takahashi, 
Quasi-Galois points, I: Automorphism groups of plane curves,
Tohoku Math. J. \textbf{71} (2019), 487--494.

\bibitem{FMT2}
S.~Fukasawa, K.~Miura, T.~Takahashi, 
Quasi-Galois points, II: Arrangements,
J. Math. Soc. Japan \textbf{77}(4) (2025), 979--1008.

\bibitem{Miura}
K.~Miura, 
A note on birational transformations belonging to Galois points. 
Beitr. Algebra Geom. \textbf{54} (2013), 303--309. 

\bibitem{Miura-Takahashi}
K.~Miura, T.~Takahashi, 
Projective Lifting Theorem, Complex Reflection Groups,
and Quasi-Galois Points for Fermat Varieties,
Preprint (arXiv:2610.09331).

\bibitem{MT1}
K.~Miura, S.~Taki, 
Quartic surfaces with a Galois point and Eisenstein $K3$ surfaces,
to appear in Rend. Sem. Mat. Univ. Padova.

\bibitem{MT2}
K.~Miura, S.~Taki, 
Quartic surfaces with an outer Galois point and $K3$ surfaces with an automorphism of order 4,
Geom. Dedicata \textbf{220}, 28 (2026).

\bibitem{MT3}
K.~Miura, S.~Taki, 
Quasi-Galois points for quartic surfaces,
Preprint (arXiv:2608.25445).

\bibitem{MY}
K.~Miura, H.~Yoshihara,
Field theory for function fields of plane quartic curves,
J. Algebra \textbf{226} (2000), 283--294.

\bibitem{Y-dual}
H.~Yoshihara, 
Function field theory of plane curves by dual curves,
J. Algebra \textbf{239} (2001), 340--355.

\bibitem{Y-quartic}
H.~Yoshihara, 
Galois points on quartic surfaces,
J. Math. Soc. Japan \textbf{53} (2001), 731--743.

\bibitem{Y-hyp}
H.~Yoshihara,
Galois points for smooth hypersurfaces,
J. Algebra \textbf{264} (2003), 520--534.

\bibitem{YF-list}
H.~Yoshihara and S.~Fukasawa,
List of problems, available at\\
 \url{https://sites.google.com/view/fukasawa-lab/open-questions-english/}
 
\end{thebibliography}
\end{document}